\documentclass[12pt,reqno]{amsart}
\usepackage[margin=0.95in]{geometry}
\usepackage{amsmath,amssymb,amsthm,mathtools}
\usepackage[expansion=false]{microtype}
\usepackage[hidelinks]{hyperref}
\newtheorem{theorem}{Theorem}[section]
\newtheorem{lemma}[theorem]{Lemma}
\numberwithin{equation}{section}

\newcommand{\cl}{\operatorname{cl}}
\newcommand{\dl}{\operatorname{dl}}
\newcommand{\GL}{\operatorname{GL}}
\title[Regular elementary abelian automorphisms]{Nilpotent intersections in groups admitting regular elementary abelian automorphisms}
\author[D. Y. Ma]{Dingying Ma}
\address{College of Mathematics and Statistics, Yili Normal University, Yining 835000, China}
\email{mady0229@hotmail.com}
\author[Y. Yang]{Yong Yang}
\address{Department of Mathematics, Texas State University, San Marcos, TX 78666, USA}
\email{yang@txstate.edu}
\date{December 15, 2026}
\begin{document}
\begin{abstract}
Let a finite group $G$ admit an elementary abelian group $V$ of automorphisms
with $C_G(V)=1$. We prove that $\bigcap_{1\ne v\in V}[G,v]$ is nilpotent.
For every odd prime $p$ and every $m\ge2$, we also construct a finite
$2$-group $G$ of derived length $3$ with a regular action of $V\cong C_p^2$
for which this intersection has nilpotency class exactly $m$.
These results answer the nilpotency question in Kourovka Problem 11.125
affirmatively and its proposed class-bound question negatively.
\end{abstract}
\maketitle
\section{Introduction}
Problem 11.125 of the \emph{Kourovka Notebook}, proposed by
P.~V.~Shumyatsky, asks about a finite group $G$ admitting a regular
elementary abelian group $V$ of automorphisms of order $p^n$, where
regular means $C_G(V)=1$. Writing $A^\#=A\setminus\{1\}$ for any group $A$, let
\[
 H=\bigcap_{v\in V^\#}[G,v].
\]
The problem asks whether $H$ is nilpotent and, if $G$ has derived length
$d$, whether the nilpotency class of $H$ is bounded in terms of $p,n,d$.
We answer the first question affirmatively and the second negatively.

We use $[g,h]=g^{-1}h^{-1}gh$, with iterated commutators associated to
the left. If $a$ is an automorphism of $G$, we write
$g^a=a(g)$ and $[g,a]=g^{-1}g^a$ and let $[G,a]$ denote the subgroup generated by all
such elements. The identity $[gh,a]=[g,a]^h[h,a]$ shows that $[G,a]$
is normal in $G$. We write $F(G)$ for the Fitting subgroup of $G$,
$\gamma_1(G)=G$, $\gamma_{i+1}(G)=[\gamma_i(G),G]$, and use $\cl(G)$
and $\dl(G)$ for nilpotency class and derived length.

\begin{theorem}\label{thm:nilpotency-full}
Let $G$ be a finite group admitting a nontrivial elementary abelian group $V$ of
automorphisms such that $C_G(V)=1$. Then
\[
 \bigcap_{1\ne v\in V}[G,v]\le F(G).
\]
In particular, this intersection is nilpotent.
\end{theorem}

For each chief factor of $G\rtimes V$ below $G$, we shall find a
nonidentity element $v\in V$ such that $[G,v]$ centralizes that factor.
The element $v$ may vary from one factor to another, but $H$ centralizes
them all. The main step is a result on faithful irreducible modules
(Theorem~\ref{lem:regular-module-kernel}).

When $p=2$, Shumyatsky and Sica proved the stronger bounded-class
conclusion; see \cite[Corollary~3.2 and p.~4192]{SS}.
For odd $p$, however, no bound of the proposed form exists.

\begin{theorem}\label{thm:unbounded}
Let $p$ be an odd prime and let $m\ge2$.
There is a finite $2$-group $G_m$ admitting a faithful action of
$V\cong C_p^2$ such that
\[
 C_{G_m}(V)=1,\qquad \dl(G_m)=3,\qquad
 \cl\left(\bigcap_{1\ne v\in V}[G_m,v]\right)=m.
\]
\end{theorem}

Thus the nilpotency class is unbounded even when
$(p,n,\dl(G))=(3,2,3)$ is fixed. Both the rank of $V$ and the
derived length of $G$ are as small as possible. Indeed, if $|V|=p$,
then $G=[G,v]$ for each $v\in V^\#$ by coprime action. Thus $G=H$
is nilpotent by Theorem~\ref{thm:nilpotency-full}, and its class is
bounded in terms of $p$ by Higman's theorem \cite{Higman}.
If $V$ is noncyclic, then $H\leq G'$ by Lemma~\ref{lem:abelianization}
below. In particular, $H$ is abelian whenever $G$ is metabelian.

\section{Coprime actions on modules and nilpotent groups}

We use two results of Berger \cite[pp.~337 and 331]{Berger1973},
as stated in \cite[pp.~340--341, Theorems A and B]{Bailey1976}.
Let $V$ be a finite abelian group acting coprimely on a nontrivial
finite soluble group $K$, and write $X=K\rtimes V$.
Let $M$ be a faithful irreducible $kX$-module with
$\operatorname{char}k\nmid |V|$ and $C_M(V)=0$.

For $L\unlhd X$, a normal $r$-subgroup $R$ of $X$ is an
\emph{$L$-support subgroup} if it has a unique maximal proper
$X$-invariant subgroup $R^*$, the quotient $L/C_L(R/R^*)$ is a
nontrivial $X$-chief factor, and $L$ centralizes every $X$-chief
factor below $R^*$.

We need the following consequences of Berger's theorems.
\begin{itemize}
\item[(A)] If $R\leq K$ is an abelian normal subgroup of $X$, then
some $D\leq V$ satisfies $C_M(D)=0$ and $[R,D]=1$.
\item[(B)] If $X$ has an $L$-support subgroup for some $L\unlhd X$
with $L\leq K$, then some $D\leq V$ satisfies $C_M(D)=0$ and
$[K,D]\leq F(K)$.
\end{itemize}
Indeed, $V$ has no section isomorphic to $C_s\wr C_s$ for any prime $s$.
For the central series $V>1$ the parameter $m$ in both theorems is
zero, since $C_M(V)=0$ and $C_M(1)=M\ne0$. The centralizer
inclusions thus give $C_R(D)=R$ in (A) and
$C_{K/F(K)}(D)=K/F(K)$ in (B).

\begin{lemma}\label{lem:nilpotent-commutator-choice}
Let $V$ be a finite abelian group acting coprimely on a finite soluble
group $K$. Let $M$ be a faithful irreducible $k[K\rtimes V]$-module,
where $\operatorname{char}k\nmid |V|$ and $C_M(V)=0$.
Then there is a subgroup $D\leq V$ such that
\[
 C_M(D)=0,\qquad [K,D]\text{ is nilpotent}.
\]
\end{lemma}

\begin{proof}
If $K$ is nilpotent, take $D=V$.
Suppose that $K$ is not nilpotent. Set $X=K\rtimes V$ and $F=F(K)$.
Let $L/F$ be a minimal normal subgroup of $X/F$ contained in $K/F$.
Thus $L/F$ is an elementary abelian $s$-group for some prime $s$.

Let $P\in\operatorname{Syl}_s(L)$. Then $L=FP$, and $P$ acts
nontrivially on $O_r(F)$ for some $r\ne s$. Otherwise $P$ would
centralize the Hall $s'$-subgroup $F_{s'}$ of $F$, giving
$L=F_{s'}\times P$. This contradicts $F=F(K)$, since $L$ is
normal in $K$ and properly contains $F$.

Choose an $X$-normal subgroup $R\leq O_r(F)$ minimal subject to
$[R,P]\ne1$. Every proper $X$-invariant subgroup of $R$ is
centralized by $P$. Thus $R$ has a unique maximal proper
$X$-invariant subgroup $R^*$, since two distinct maximal ones
would generate $R$. If $P$ centralized $R/R^*$, coprime action
would give $R=C_R(P)R^*=C_R(P)$, a contradiction.

The group $F$ centralizes every $X$-chief factor below $R$.
Indeed, $O_r(F)$ acts trivially on each such factor as a normal
$r$-subgroup of $X$ acting on an irreducible module in characteristic
$r$, and the other Sylow subgroups of $F$ centralize $R$.
Since $L/F$ is an $X$-chief factor and $P$ acts nontrivially on
$R/R^*$, we have $C_L(R/R^*)=F$. Also $L=FP$ centralizes every
$X$-chief factor below $R^*$. Thus $R$ is an $L$-support subgroup,
and (B) gives $D\leq V$ with $C_M(D)=0$ and $[K,D]\leq F(K)$.
\end{proof}

\begin{lemma}\label{lem:critical-centralization}
Let $V$ be a nontrivial finite elementary abelian $p$-group acting coprimely on a
finite nilpotent group $P$, and suppose that $C_P(V)=1$.
If $D\leq V$ centralizes every $V$-invariant abelian normal subgroup
of $P$, then $D$ centralizes $P$.
\end{lemma}

\begin{proof}
Let $Q$ be a Sylow $r$-subgroup of $P$.
By Thompson's critical subgroup theorem, $Q$ has a characteristic
subgroup $C$ such that
\[
 [Q,C]\leq Z(C),\qquad C/Z(C)\text{ is elementary abelian},
\]
and every nontrivial $r'$-automorphism of $Q$ acts nontrivially on $C$.
These standard properties are stated, for example, in
\cite[Section~2]{BensonGrodalHenke2014}.
The subgroup $Z(C)$ is a $V$-invariant abelian normal subgroup of $P$,
so $D$ centralizes it.

Fix $b\in D^\#$ and let $B$ be any hyperplane of $V$.
If $b\in B$, then $b$ centralizes $C_C(B)$. Suppose that $b\notin B$
and let $U=C_C(B)$.
Since $V=\langle B,b\rangle$ and $b$ centralizes $Z(C)$,
\[
 U\cap Z(C)=C_{Z(C)}(B)=C_{Z(C)}(V)=1.
\]
Thus $U$ is abelian, because $U'\leq C'\cap U\leq Z(C)\cap U$.
The subgroup $UZ(C)$ is abelian and $V$-invariant: the latter follows
from the commutativity of $V$. It is normal in $P$: $[Q,C]\leq Z(C)$, and the other Sylow
subgroups of $P$ centralize $C$.
The hypothesis therefore implies that $b$ centralizes $U$.

Thus $b$ centralizes $C_C(B)$ for every hyperplane $B$ of $V$.
By coprime action \cite[Lemma~2.1(3)]{SS},
\[
 C=\langle C_C(B):B\text{ a hyperplane of }V\rangle.
\]
For $|V|=p$ this equality is immediate, since the only hyperplane is $1$.
Hence $b$ centralizes $C$.
The critical subgroup theorem implies that $b$ centralizes $Q$.
As this holds for every Sylow subgroup of $P$ and every $b\in D$,
the result follows.
\end{proof}

\section{Proof of the nilpotency theorem}

We first show that some nonidentity element of $V$ centralizes $K$
when $V$ acts regularly on $K$ and has no nonzero fixed vector on
a faithful irreducible module for $K\rtimes V$.

\begin{theorem}\label{lem:regular-module-kernel}
Let $V$ be a nontrivial finite elementary abelian $p$-group acting coprimely on a
finite soluble group $K$, with $C_K(V)=1$.
Let $M$ be a nonzero faithful irreducible $k[K\rtimes V]$-module,
where $\operatorname{char}k\ne p$ and $C_M(V)=0$.
Then $C_V(K)\ne1$.
\end{theorem}

\begin{proof}
By Lemma~\ref{lem:nilpotent-commutator-choice}, we may choose
$D\leq V$ minimal subject to $C_M(D)=0$ and $P=[K,D]$ being
nilpotent. Since $M\ne0$, we have $D\ne1$. We prove that $P=1$.

Suppose that $P\ne1$. Then $P$ is normal in $K$ and invariant under
$V$, since $V$ is abelian. Also $PD\unlhd KV$, since $[K,D]=P$.
By coprime action $K=P C_K(D)$, so $KV=PT$ with $T=C_K(D)V$.
In particular, $T$ centralizes $D$.

Let $R$ be any $D$-invariant abelian normal subgroup of $P$.
We show that $[R,D]$ acts trivially on every irreducible
$PD$-submodule $U$ of $M$. By Clifford theory, the $KV$-conjugates
of $U$ span $M$. Since $KV=PT$, the $T$-conjugates alone suffice.

Let bars denote images on $U$. If $\overline P=1$, the assertion
is clear. Otherwise $\overline{PD}=\overline P\rtimes\overline D$
by coprimality, and $C_U(\overline D)=0$. Applying (A) to
$\overline R$ and taking the inverse image in $D$, we obtain
$E\leq D$ such that
\[
 C_U(E)=0,\qquad [R,E]\leq C_P(U),
\]
where $C_P(U)$ is the kernel of the action of $P$ on $U$.
Since $T$ centralizes $E$, every $T$-conjugate of $U$ has zero
$E$-fixed space. Their sum is $M$, so averaging over $E$ gives
$C_M(E)=0$. Moreover, $[K,E]\leq P$ is nilpotent. Minimality
forces $E=D$, as desired.

By Clifford theory $M$ is completely reducible over $PD$.
Thus $[R,D]$ acts trivially on $M$, and faithfulness gives $[R,D]=1$.
In particular, $D$ centralizes every $V$-invariant abelian normal
subgroup of $P$. Since $C_P(V)=1$, Lemma~\ref{lem:critical-centralization}
gives $[P,D]=1$. Now $K=P C_K(D)$ implies $[K,D]=1$, a contradiction.
Hence $1\ne D\leq C_V(K)$.
\end{proof}

\begin{proof}[Proof of Theorem~\ref{thm:nilpotency-full}]
Write $|V|=p^n$. The $V$-orbits on $G$ give
$|G|\equiv |C_G(V)|=1\pmod p$, so the action is coprime.
By Martineau's theorem \cite{Martineau1972}, $G$ is soluble.

Let $M$ be any chief factor of $X=G\rtimes V$ below $G$, and let
$K$ and $B$ be the images of $G$ and $V$ on $M$, respectively.
Then $M$ is a faithful irreducible module for $K\rtimes B$ over
a field of prime order $r\ne p$. Coprime fixed-point lifting gives
$C_M(B)=0$ and, since $K\cong G/C_G(M)$, also $C_K(B)=1$.
By Theorem~\ref{lem:regular-module-kernel}, some $1\ne b\in B$
centralizes $K$. For any preimage $v\in V$ of $b$, the subgroup
$[G,v]$ therefore centralizes $M$.

Thus $H$ centralizes every $X$-chief factor below $G$. Intersecting
$H$ with the terms of an $X$-chief series from $1$ to $G$ gives
a central series of $H$. Since $H$ is normal in $G$, we have $H\leq F(G)$.
\end{proof}

\section{Examples of unbounded nilpotency class}

We first give a bound on $H$ that holds without the assumption
$C_G(V)=1$.

\begin{lemma}\label{lem:abelianization}
Let a noncyclic elementary abelian $p$-group $V$ act coprimely on
a finite group $G$. Then
\[
 \bigcap_{v\in V^\#}[G,v]\leq G'.
\]
\end{lemma}

\begin{proof}
Write $A=G/G'$ additively and choose $W\leq V$ of order $p^2$.
For $B\leq W$, let $N_B=\sum_{b\in B}b$ in $\operatorname{End}(A)$.
If $B=\langle b\rangle$ has order $p$, then $N_B(b-1)=0$.
Thus every element $x$ in the image of the intersection in $A$
satisfies $N_Bx=0$ for each such $B$, and hence $N_Wx=0$ by
summing over the cosets of $B$ in $W$.

Each nonidentity element of $W$ belongs to exactly one of its
$p+1$ subgroups of order $p$. Consequently,
\[
 \sum_{\substack{B\leq W\\ |B|=p}}N_B=p\,\mathrm{id}_A+N_W.
\]
Applying both sides to $x$ gives $px=0$. Since $p\nmid |A|$,
we have $x=0$.
\end{proof}

We now prove Theorem~\ref{thm:unbounded}.
Fix an odd prime $p$ and an integer $m\geq2$. We write $G$ for $G_m$.
We construct $G=M\rtimes K$ so that $K'$ acts on $M$ by scalar
matrices. Products of the operators $z-I$ with $z\in K'$ will
determine the class of $H$.

\subsection{Construction of the group}
Choose a finite field $\mathbb F$ of characteristic $2$ containing an element
$\omega$ of order $p$. Let
\[
 R=\mathbb F[x_1,\ldots,x_m,y_1,\ldots,y_m]/
       (x_1^2,\ldots,x_m^2,y_1^2,\ldots,y_m^2).
\]
We use the same letters for the images of the variables in $R$.
Let $\mathfrak m$ be the ideal generated by all the variables.
The squarefree monomials form an $\mathbb F$-basis of $R$. Let $M=R^2$, regarded
as an additive group of column vectors, with basis $e_1,e_2$ over $R$.
Write $I$ for the identity matrix and $E_{ij}$ for the usual matrix units.
For $c\in \mathbb F$, define
\[
 X_i(c)=I+c x_iE_{21},\qquad
 Y_j(c)=I+c y_jE_{12}.
\]
Let $K\leq\GL_2(R)$ be generated by all these matrices.
The $X_i(c)$ commute with one another, as do the $Y_j(c)$, and all these
matrices have order at most $2$. Their commutator is
\begin{equation}\label{eq:commutator}
 [X_i(c),Y_j(d)]=(1+cd\,x_i y_j)I.
\end{equation}
Indeed, the other terms in the matrix commutator contain $x_i^2$ or
$y_j^2$, and hence vanish.

Define
\[
 z_{ij}(c)=(1+c x_i y_j)I,
 \qquad Z=\langle z_{ij}(c):1\leq i,j\leq m,\ c\in \mathbb F\rangle.
\]
These are central matrices in $K$ of order at most $2$. Thus
$K'\le Z$, while
$z_{ij}(c)=[X_i(c),Y_j(1)]$ for every $i,j,c$. Hence
$K'=Z$.

The coordinates of $K/Z$ and $Z$ can be read off in degrees one
and two, respectively. Indeed, every coset of $Z$ has a representative
\[
 \prod_i X_i(c_i)\prod_j Y_j(d_j)
 \equiv I+\sum_i c_ix_iE_{21}+\sum_j d_jy_jE_{12}
 \pmod{\mathfrak m^2}.
\]
Since $Z$ is trivial modulo $\mathfrak m^2$, the linear terms
determine all the $c_i,d_j$ uniquely. Similarly, every element of
$Z$ has the form
\[
 \prod_{i,j}z_{ij}(c_{ij})\equiv
 \left(1+\sum_{i,j}c_{ij}x_iy_j\right)I\pmod{\mathfrak m^3}.
\]
The monomials $x_i y_j$ are linearly independent modulo
$\mathfrak m^3$, so the $c_{ij}$ are unique as well. Both sets
of coordinates add under multiplication. Thus
\[
 K/Z\cong(\mathbb F,+)^{2m},\qquad Z\cong(\mathbb F,+)^{m^2}.
\]
The group $K$ is therefore a finite $2$-group of class $2$.
Define
\[
 G=M\rtimes K
\]
using the natural action of $K$ on $M$.

\subsection{The regular action}
Let $V=\langle\omega\rangle\times\langle\omega\rangle\cong C_p^2$.
For $a=(\lambda,\mu)\in V$, let $\sigma_a$ be the $\mathbb F$-algebra
automorphism of $R$ given by
\[
 \sigma_a(x_i)=x_i,\qquad \sigma_a(y_j)=\lambda\mu\,y_j.
\]
Define an $\mathbb F$-linear automorphism of the additive group $M$ by
\[
 T_a(r e_1+s e_2)
   =\lambda\sigma_a(r)e_1+\lambda^2\sigma_a(s)e_2.
\]
The maps $T_a$ form an action of $V$. They normalize $K$, since
\begin{align*}
 T_aX_i(c)T_a^{-1}&=X_i(\lambda c),\\
 T_aY_j(c)T_a^{-1}&=Y_j(\mu c),\\
 T_az_{ij}(c)T_a^{-1}&=z_{ij}(\lambda\mu c).
\end{align*}
Hence $V$ acts by automorphisms on $G=M\rtimes K$.

For $a_0=(\omega,\omega^{-1})$, the ring automorphism $\sigma_{a_0}$ is
the identity, and $T_{a_0}$ acts on $M$ as
$\operatorname{diag}(\omega,\omega^2)$. Both diagonal entries differ
from $1$, since $p$ is odd. Hence $C_M(V)=0$.
On $K/Z$, the $X$-coordinates are multiplied by $\lambda$ and the
$Y$-coordinates by $\mu$, so $C_{K/Z}(V)=1$.
On $Z$ each coordinate $c_{ij}$ is multiplied by $\lambda\mu$,
so $C_Z(V)=1$.
Thus
\[
 C_K(V)=1\quad\hbox{and}\quad C_G(V)=1.
\]
The action is faithful already on $K/Z$: an element acting trivially
there must have $\lambda=\mu=1$.

\subsection{Nilpotency class and derived length}
Let $H=\bigcap_{a\in V^\#}[G,a]$. We shall prove that
\begin{equation}\label{eq:zinh}
 [M,Z]Z\leq H\leq G'
\end{equation}
and that $[M,Z]Z$ and $G'$ both have class $m$.
The second inclusion follows from Lemma~\ref{lem:abelianization}.

If $a=(\lambda,\mu)\ne(1,1)$ and $\lambda\ne1$, then
$X_i(\mathbb F)\leq[G,a]$ for every $i$, because
$[X_i(c),a]=X_i((\lambda-1)c)$ and $\lambda-1$ is invertible in $\mathbb F$.
Normality and \eqref{eq:commutator} imply $Z\leq[G,a]$.
If $\lambda=1$, then $\mu\ne1$, and
$Y_j(\mathbb F)\leq[G,a]$ for every $j$. Again $Z\leq[G,a]$.
Thus $Z\leq H$, and normality of $H$ gives $[M,Z]\leq H$.
This proves \eqref{eq:zinh}.

Every element of $K$ is congruent to $I$ modulo $\mathfrak m$.
Thus $[M,K]\leq\mathfrak m M$ and $G'\leq L=(\mathfrak m M)\rtimes Z$.
Since each $z\in Z$ is congruent to $I$ modulo $\mathfrak m^2$,
we have $[\mathfrak m^iM,Z]\leq\mathfrak m^{i+2}M$ for $i\geq1$.
Both $\mathfrak m M$ and $Z$ are abelian, so induction gives
\[
 \gamma_{c+1}(L)\leq\mathfrak m^{2c+1}M\qquad(c\geq1).
\]
Every monomial of degree $2m+1$ repeats a variable. Hence
$\mathfrak m^{2m+1}=0$ and $\cl(G')\leq m$.

For $1\leq i\leq m$, let $z_i=z_{ii}(1)$.
All the $z_i$ and
$h=[e_1,z_1]=x_1y_1e_1$ belong to $[M,Z]Z$.
Since $z_i$ acts by the scalar $1+x_i y_i$, induction gives
\[
 [h,z_2,\ldots,z_m]
   =(x_1y_1x_2y_2\cdots x_my_m)e_1\ne0.
\]
This vector is nonzero since the monomial is squarefree. Hence $\gamma_m([M,Z]Z)\ne1$. By \eqref{eq:zinh},
\[
 \cl([M,Z]Z)=\cl(H)=\cl(G')=m.
\]

Since $G'$ lies in the metabelian group $L$, we have $G'''=1$.
On the other hand, $G'$ contains the nonabelian subgroup $H$,
so $G''\ne1$. Thus $\dl(G)=3$, completing the proof of
Theorem~\ref{thm:unbounded}.

\section*{Acknowledgments}
The author was supported by Simons Foundation Award No.~918096.
OpenAI's ChatGPT was used for mathematical exploration and editorial assistance.
The author checked the final arguments and is responsible for the contents of the paper.


\begin{thebibliography}{6}
\bibitem{Bailey1976}
B.~J.~Bailey,
Nilpotent groups acting fixed point freely on solvable groups,
\emph{Bull. Austral. Math. Soc.} \textbf{15} (1976), no.~3, 339--346.

\bibitem{BensonGrodalHenke2014}
D.~J.~Benson, J.~Grodal, and E.~Henke,
Group cohomology and control of $p$-fusion,
\emph{Invent. Math.} \textbf{197} (2014), no.~3, 491--507.

\bibitem{Berger1973}
T.~R.~Berger,
Automorphisms of solvable groups,
\emph{J. Algebra} \textbf{27} (1973), 311--340.

\bibitem{Higman}
G.~Higman,
Groups and rings which have automorphisms without non-trivial fixed elements,
\emph{J. London Math. Soc.} \textbf{32} (1957), 321--334.

\bibitem{Martineau1972}
R.~P.~Martineau,
Elementary abelian fixed point free automorphism groups,
\emph{Quart. J. Math. Oxford Ser. (2)} \textbf{23} (1972), no.~2, 205--212.

\bibitem{SS}
P.~Shumyatsky and C.~Sica,
On groups admitting a fixed-point-free elementary $2$-group of automorphisms,
\emph{Comm. Algebra} \textbf{38} (2010), no.~11, 4188--4192.
\end{thebibliography}
\end{document}